\documentclass[11pt]{article}
\usepackage{amssymb, amsmath, amsthm}
\usepackage{mathtools}
\usepackage[colorlinks=true, linkcolor=blue, citecolor=blue, urlcolor=blue]{hyperref}
\usepackage{lipsum}
\usepackage{enumitem}
\usepackage{xcolor}
\usepackage{verbatim}

\usepackage{flexart}
\newcommand{\HumanLabel}{
({\bfseries\sffamily\color{humancolor!70}Human})
}
\newcommand{\AILabel}{
({\bfseries\sffamily\color{aicolor!70}AI})
}
\flexset{
titlefont = \large
\bfseries
\spaceskip1.3
\fontdimen2\font
plus1.3
\fontdimen3,
aboveprimary = 0.2em,
secondarylabel = {\secondaryAuthorsLabel},
thmplainabove = 0.6em,
thmdefinitionabove = 0.6em,
thmplainbelow = 0em,
thmdefinitionbelow = 0em,
proofabove = 0em,
proofparindent = 0em,
}
\usepackage[many]{tcolorbox} 
\usepackage[normalem]{ulem} 

\newlength{\framelinewidth}
\newlength{\marginsep}
\newlength{\defparindent}
\newlength{\boxparskip}
\definecolor{aicolor}{HTML}{038DFC} 
\definecolor{editedaicolor}{HTML}{2B65C6}
\definecolor{humancolor}{HTML}{22AA22}  
\definecolor{aiassistedcolor}{HTML}{003300}
\definecolor{defaultcolback}{HTML}{FFFFFF}  
\newcommand{\opacityFrame}{0.5} 
\newcommand{\opacityText}{0.7} 

\newif\iffootaux
\newcounter{footaux}
\newcounter{auxpage}
\makeatletter

\def\tcb@footnote@setup{
\let\footnotetext=\footaux
\let\footnote=\footnoteaux
}
  
\def\footnoteaux{\@ifnextchar[\@xfootnoteaux{\stepcounter{footnote}%
  \footnotemark[\thefootnote]\@footaux[\thefootnote]}}
  
\def\@xfootnoteaux[#1]{\footnotemark[#1]\@footaux[#1]}

\def\footaux{\@ifnextchar[\@footaux{\@footaux[\thefootnote]}}
\def\@footaux[#1]#2{\protected@write{\@auxout}{\let\theauxpage\relax}{\string\newfootnote{\theauxpage}{#1}{#2}}}

\newcommand{\newfootnote}[3]{
  \ifnum#1=1\relax
    \footnotetext[#2]{#3}%
  \else
    \stepcounter{footaux}%
    \expandafter\xdef\csname footauxpage\thefootaux\endcsname{#1}%
    \expandafter\xdef\csname footauxnumber\thefootaux\endcsname{#2}%
    \expandafter\protected@xdef\csname footauxtext\thefootaux\endcsname{#3}%
  \fi}

\newcommand{\addfootaux}{\loop
  \@ifundefined{footauxpage\thefootaux}{\footauxfalse}{%
    \count1=\csname footauxpage\thefootaux\endcsname\relax
    \advance\count1 by -1
    \ifnum\count1=\value{auxpage}%
      \expandafter\let\expandafter\footauxnumber\csname footauxnumber\thefootaux\endcsname
      \expandafter\let\expandafter\footauxtext\csname footauxtext\thefootaux\endcsname
      \footnotetext[\footauxnumber]{\footauxtext}%
      \footauxtrue
    \else
      \footauxfalse
    \fi}
  \iffootaux
    \global\expandafter\let\csname footauxpage\thefootaux\endcsname\relax
    \global\expandafter\let\csname footauxnumber\thefootaux\endcsname\relax
    \global\expandafter\let\csname footauxtext\thefootaux\endcsname\relax
    \stepcounter{footaux}%
  \repeat
\stepcounter{auxpage}}
\makeatother

\AtBeginDocument{\setcounter{footaux}{1}}
\AddToHook{shipout/after}{\addfootaux}

\makeatletter
\tcbset{
    roundbox/.style={
    rounded corners,
    arc=3mm,
    boxrule=\framelinewidth
  },
  rectanglebox/.style={
    sharp corners,  
    boxrule=\framelinewidth
  },
    linemargin/.style={
    sharp corners,   
    leftrule=\framelinewidth,    
    rightrule=-0.1mm,            
    toprule=-0.1mm,              
    bottomrule=-0.125mm,         
    colback=white,  
    oversize,
    left=\marginsep,                                
    right=\marginsep,
    top=0.5pt,
    bottom=0.5pt,
    before skip=0.5\baselineskip,
    after skip=0.5\baselineskip
  },
  alignoptions/.style={
    left=\marginsep,                                   
    right=\marginsep,
    top=0.5pt,
    bottom=0.5pt,
    before skip=0.5\baselineskip,
    after skip=\parskip,
    before upper={
    \parindent=\defparindent
    \setlength{\parskip}{\boxparskip}
    }
  },
  footnoteformat/.style={
  before upper app=\tcb@footnote@setup
  }
}
\makeatother

\tcbset{
  enhancebreak/.style={
    enhanced,
    breakable,    
    skin first=enhanced,
    skin middle=enhanced,
    skin last=enhanced,
    oversize,
  },
}

\newtcolorbox{labeledblock}[3][]{
    colframe=#2,opacityframe=\opacityFrame,
    enhancebreak, alignoptions, linemargin, 
    colback=white,
    overlay={
    \node[
    #2, font=\tiny\bfseries\sffamily, 
    rotate=90, anchor=east, align=right,
    text opacity=\opacityText
      ]
      at ([xshift=-\marginsep-\framelinewidth/2, yshift=3pt]frame.north west) {#3};
    }, footnoteformat,
    #1
}

\newtcolorbox{humanblock}[1][]{
    colframe=humancolor, opacityframe=\opacityFrame,
    enhancebreak, alignoptions, linemargin,
    colback=white,
    overlay={
    \node[
    humancolor, font=\tiny\bfseries\sffamily, 
    rotate=90, anchor=east, align=right, 
    text opacity=\opacityText
      ]
      at ([xshift=-\marginsep-\framelinewidth/2, yshift=3pt]frame.north west) {Human};
    }, footnoteformat,
    #1
}

\newtcolorbox{aiassistedblock}[1][]{
    colframe=aiassistedcolor, opacityframe=\opacityFrame,
    enhancebreak, alignoptions, linemargin,
    colback=white,
    overlay={
    \node[aiassistedcolor, font=\tiny\bfseries\sffamily, rotate=90, anchor=east, align=right,
      text opacity=\opacityText
      ]
      at ([
      xshift=-\marginsep-\framelinewidth/2-4pt, yshift=3pt
      ]frame.north west) {Human: \\ AI-assisted};
    }, footnoteformat,
    #1
}

\newtcolorbox{aiblock}[1][]{
    colframe=aicolor, opacityframe=\opacityFrame,
    enhancebreak, alignoptions, linemargin, 
    colback=white,
    overlay={
    \node[aicolor, font=\tiny\bfseries\sffamily, rotate=90, anchor=east, align=right,
      text opacity=\opacityText
      ]
      at ([xshift=-\marginsep-\framelinewidth/2, yshift=3pt]frame.north west) {AI};
    }, footnoteformat,
    #1
}

\newtcolorbox{editedaiblock}[1][]{
    colframe=editedaicolor, opacityframe=\opacityFrame,
    enhancebreak, alignoptions, linemargin, 
    colback=white,
    overlay={
    \node[editedaicolor, font=\tiny\bfseries\sffamily, rotate=90, anchor=east, align=right,
      text opacity=\opacityText
      ]
      at ([
      xshift=-\marginsep-\framelinewidth/2, yshift=3pt]frame.north west) {Edited AI};
    }, footnoteformat,
    #1
}

\gdef\dashpattern{\kern.05em\lower.3ex\vbox{\hrule width.2em\kern.1ex}}

\def\humanul{\textcolor{humancolor}\bgroup\markoverwith{\kern.05em\lower.3ex\vbox{\hrule width.2em\kern.1ex}\kern.05em}\ULon}

\def\aiul{\textcolor{aicolor}\bgroup\markoverwith{\kern.05em\lower.3ex\vbox{\hrule width.2em\kern.1ex}\kern.05em}\ULon}
\newcommand{\Muse}{\footnotesize with {Muse Spark} via {\ttfamily \href{http://meta.ai}{meta.ai}}}

\numberwithin{equation}{section}

\definecolor{humanblock}{HTML}{22AA22}
\definecolor{editedaiblock}{HTML}{0081FB}

\newtheorem{theorem}{Theorem}[section]
\newtheorem{proposition}[theorem]{Proposition}
\newtheorem{lemma}[theorem]{Lemma}
\newtheorem{corollary}[theorem]{Corollary}
\theoremstyle{remark}
\newtheorem{remark}[theorem]{Remark}

\newcommand{\R}{\mathbb R}
\newcommand{\eps}{\varepsilon}
\newcommand{\sphere}{\mathbb S}

\title[Blow-up biharmonic NLS]{Finite-time blow-up of radial negative-energy solutions for the mass-critical biharmonic nonlinear Schr\"odinger equation}

\primaryauthors{
{\scshape Leonard Dinh}
\\
\Muse
}

\newcommand{\secondaryAuthorsLabel}{Reviewed by}

\secondaryauthors{
{\scshape Fazel Hadadifard} 
\and 
{\scshape Salem Selim}
}

\flexabstract{
We resolve an open question of Boulenger--Lenzmann \cite{BL} for the focusing mass-critical biharmonic nonlinear Schrödinger equation
\[
i\partial_tu=\Delta^2u-|u|^{8/N}u,\qquad (t,x)\in I\times \mathbb R^N, \qquad N\ge2.
\]
We prove that every radial solution with negative energy and initial data in $H^2(\mathbb R^N)$ blows up in finite time, both forward and backward. This removes the previously unresolved possibility of blow-up occurring only at infinite time. The proof uses a new exponentially localized virial argument, together with a radial interpolation estimate adapted to the fourth-order dispersion, and leads to a quartic Riccati inequality forcing finite-time blow-up. We remark on the use of AI in this research, see Statement of AI Use.
}

\begin{document}
\maketitle

\section{Introduction and statement of the result}

\begin{humanblock}

We consider the focusing homogeneous biharmonic nonlinear Schr\"odinger equation
\begin{equation}\label{eq:bnls}
 \begin{cases}
 i\partial_tu=\Delta^2u-|u|^{8/N}u,\\
 u(0)=u_0\in H^2(\R^N),
 \end{cases}
 \qquad N\ge2.
\end{equation}
The exponent $8/N$ is mass-critical: the scaling
\begin{equation}\nonumber
 u_\lambda(t,x)=\lambda^{N/2}u(\lambda^4t,\lambda x)
\end{equation}
preserves both \eqref{eq:bnls} and the $L^2$ norm. Along the maximal $H^2$-solution, the conserved mass and energy are
\begin{equation}\nonumber
 M(u)=\|u(t)\|_2^2,
 \qquad
 E(u)=\frac12\|\Delta u(t)\|_2^2
 -\frac{N}{2N+8}\|u(t)\|_{2+8/N}^{2+8/N}.
\end{equation}
\end{humanblock}

\begin{aiblock}
The biharmonic nonlinear Schr\"odinger equation arises as a higher-order dispersive correction to the classical nonlinear Schr\"odinger equation. It was introduced by Karpman \cite{Karpman} and by Karpman and Shagalov \cite{KS} in the study of intense laser beams propagating through bulk media with Kerr nonlinearity, where a small fourth-order dispersive effect is added to the usual Schr\"odinger dynamics. Beyond this physical motivation, the equation has become a natural model for understanding how higher-order dispersion changes the qualitative behavior of nonlinear Hamiltonian evolution equations, in particular the competition between dispersion and self-focusing.

The first systematic mathematical study was carried out by Fibich, Ilan and Papanicolaou \cite{FIP}. They proved global existence of $H^2$-solutions in the $L^2$-subcritical regime and for small $L^2$-data at the mass-critical power, and also presented numerical evidence for finite-time blow-up of sufficiently large solutions. On the linear side, Ben-Artzi, Koch and Saut \cite{BKS} established sharp dispersive estimates for the fourth-order Schr\"odinger flow. These estimates laid the foundation for the corresponding Strichartz theory and the $H^2$ local well-posedness results developed by Pausader \cite{Pausader-DPDE}. Pausader also obtained global well-posedness results in the energy-critical setting \cite{Pausader-DPDE,Pausader-DCDS,Pausader-JFA}; see also Miao, Xu and Zhao \cite{MXZ}.

The focusing problem is more delicate, since the nonlinear attraction can overcome dispersion and drive concentration of the solution. A major step was made by Boulenger and Lenzmann \cite{BL}, who developed localized virial and Riesz-bivariance methods for biharmonic NLS and established a general blow-up theory in the mass-critical and mass-supercritical regimes. Their work was followed by several developments. Bonheure, Cast\'eras, Gou and Jeanjean \cite{BCGJ} proved strong instability of standing waves by blow-up and obtained finite-time blow-up results in the mass-supercritical regime. Dinh \cite{Dinh} established sharp scattering-versus-blow-up dynamics for radial solutions in the mass-supercritical and energy-critical settings, while Gou \cite{Gou} extended a number of blow-up results to cylindrically symmetric solutions. See also related work in~\cite{BCGJ-TAMS, FJMM, FJNZ, Komada, ZWCXX}.

Despite this progress, the most basic finite-time blow-up question in the homogeneous mass-critical case remained unresolved. Boulenger and Lenzmann \cite[Theorem~3]{BL} proved that every radial negative-energy solution either blows up in finite time or exists globally and grows up as $t\to\infty$. In the homogeneous case, their argument leaves open the possibility of a global solution satisfying 
\begin{equation}\label{eq:BL-blowup}
    \|\Delta u(t)\|_2 \ge C t^2
\end{equation}
for all sufficiently large times, with stronger subsequential growth in dimensions $N\ge5$. They pointed out explicitly that, in the absence of lower-order dispersion, their method does not yield finite-time blow-up and conjectured that finite-time blow-up should nevertheless always occur \cite[Remarks~2 and~4 following Theorem~3]{BL}. Theorem~\ref{thm:main} confirms this conjecture for the homogeneous mass-critical biharmonic NLS
in every dimension $N\ge2$.
\end{aiblock}

\begin{humanblock}
\begin{theorem}[Finite-time radial blow-up]\label{thm:main}
Let $N\ge2$, let $u_0\in H^2_{\rm rad}(\R^N)$, and let
\[
 u\in C((-T_-,T_+);H^2_{\rm rad}(\R^N))
\]
be the maximal solution of \eqref{eq:bnls}. If $E(u_0)<0$, then
\[
 T_+<\infty\qquad\text{and}\qquad T_-<\infty.
\]
In particular,
\[
 \lim_{t\uparrow T_+}\|u(t)\|_{H^2}=\infty,
 \qquad
 \lim_{t\downarrow -T_-}\|u(t)\|_{H^2}=\infty.
\]
\end{theorem}

As a direct consequence of Theorem~\ref{thm:main}, we obtain a finite-time version of the strong instability result of Bonheure, Cast\'eras, Gou and Jeanjean \cite{BCGJ}. At the homogeneous mass-critical endpoint, their result gives instability by finite-time or infinite-time blow-up (see \cite[Theorem 1.2]{BCGJ}). Theorem~\ref{thm:main} excludes the latter possibility.

For completeness, let us first recall the notion of a ground state. Let $\omega\in\mathbb R$. A nontrivial solution $Q\in H^2(\mathbb R^N)$ of
\begin{equation}\label{eq:ground-state}
\Delta^2Q+\omega Q-|Q|^{8/N}Q=0
\end{equation}
is called a ground state if it minimizes the action
\[
S_\omega(v)=E(v)+\frac{\omega}{2}M(v)
\]
among all nontrivial solutions of \eqref{eq:ground-state}. The Pohozaev identities \cite[Lemma~2.1]{BCGJ} imply that any such
nontrivial solution necessarily satisfies $\omega>0$.

\begin{corollary}[Strong instability by finite-time blow-up] \label{coro-insta}
Let $N\geq2$ and $\omega>0$. Let $Q\in H^2_{\rm rad}(\mathbb R^N)$ be a radial ground state of \eqref{eq:ground-state}. Then the standing wave
\[
u(t,x)=e^{i\omega t}Q(x)
\]
is strongly unstable by finite-time blow-up. More precisely, for every $\varepsilon>0$ there exists $u_0\in H^2_{\rm rad}(\mathbb R^N)$ such that
\[
\|u_0-Q\|_{H^2}<\varepsilon
\]
and the corresponding solution of \eqref{eq:bnls} blows up in finite time.
\end{corollary}
\end{humanblock}

\begin{aiblock}
\begin{remark}[Relation to recent second-order work and novelty]
A closely related defect-to-Riccati mechanism was introduced very recently by Nguyen and Dinh \cite{ND} for the four-dimensional mass-critical quadratic Schr\"odinger system without mass resonance. In that second-order problem, an exponentially localized quadratic multiplier produces a weighted first-order kinetic defect
\[
\omega_R(x)=1-e^{-|x|^2/R^2}.
\]
A radial weighted interpolation absorbs the nonlinear localization error, while the localized virial itself is controlled by the square root of the same defect. This yields a quadratic Riccati inequality and rules out the global grow-up branch left by earlier virial arguments.

The present proof is motivated by that architecture, but its fourth-order realization requires genuinely new ingredients.

First, the defect must vanish quartically at the origin, not quadratically. We use
\[
\omega_R(x)=1-e^{-|x|^4/R^4},
\]
which changes the natural remainder scale to $R^{-4}$ and matches the $\Delta^2$ homogeneity.

Second, the coercive quantity is a weighted Hessian defect rather than a weighted gradient defect. Controlling the mass-critical nonlinear error therefore needs a new radial estimate of second order. After rescaling to a fixed annulus, the differentiated term appears with power $1/N$; this dimensional gain is exactly what makes absorption possible for all $N\ge2$ at the endpoint.

Third, the biharmonic commutator produces lower-order terms with derivatives of the multiplier up to sixth order. These terms have to be recovered from the Hessian defect by one more integration by parts, which is harmless in second order but essential here.

Finally, the localized virial quantity is no longer controlled by the square root of the defect, as in the second-order problem. Using the pointwise bound of the exponential weight together with the weighted gradient estimate, we obtain only a fourth-root control of the localized virial quantity. So, the resulting Riccati differential inequality is quartic rather than quadratic. This still forces a finite-time contradiction and hence finite-time blow-up.

Thus the novelty is not the abstract defect-to-Riccati principle itself, but its Hessian-level, quartic implementation for fourth-order dispersion together with the radial estimate that makes the mass-critical nonlinearity absorbable in every $N\ge2$.
\end{remark}
\end{aiblock}

\begin{humanblock}
Let us briefly explain the main idea of the proof. Our argument is based on the localized virial method introduced by Ogawa-Tsutsumi \cite{OT}. For a radial weight $\phi_R$, we consider the localized virial quantity
\[
M_R(t):=2 \operatorname{Im} \int_{\mathbb R^N}\bar u(t,x) \nabla\phi_R(x)\cdot\nabla u(t,x)dx.
\]
To better motivate our main argument, let us recall the mechanism leading to the blow-up alternative in \cite{BL}. Boulenger-Lenzmann use a truncated quadratic weight, i.e. 
\begin{equation} \label{eq:BL-phiR}
\phi_R(x)= \begin{cases}
    |x|^2/2, &|x|\le R, \\
    \text{constant}, &|x|\ge 10R,
    \end{cases}
\end{equation} 
with a refined construction in \cite[Appendix B]{BL}. After estimating the localization errors the virial identity takes the form (see \cite[(7.12)]{BL}),
\[
M_R'(t)\le 16E(u_0)-H_R(t)+O(\eta^{-1} R^{-2}) + O(\eta^{1/2}),
\]
where
\[
H_R(t)=8\int_{\mathbb R^N}\Bigl(1-\phi_R''-\eta\big[R^4 A_R^2+(B_R)^{N/2}\big]\Bigr)|\partial_r^2u|^2 dx\ge0
\]
with
\[
A_R=4\partial^2_r \Delta \phi_R + 2\Delta^2 \phi_R, \quad B_R=\frac{8N}{4+N} (N-\Delta \phi_R).
\]
for $\eta\le\eta_0$ small independent of $R\ge1$, see \cite[(7.13)]{BL}. In particular, choosing $\eta>0$ sufficiently small depending only on $E(u_0)<0$ and $M(u_0)$ and then $R$ sufficiently large depending on $\eta$, and discarding the non-positive term $-H_R(t)$, we obtain the uniform bound
\begin{equation} \label{eq:BL-intro}
M_R'(t)\le 8E(u_0)=:-c<0\quad\text{for all }t\in[0,T_+).
\end{equation}
Hence $M_R(t)\lesssim -t$ for large $t$ if $T_+=+\infty$. Combined with
\[
|M_R(t)|\lesssim \|\Delta u(t)\|_2^{1/2},
\]
this yields blow-up bound \eqref{eq:BL-blowup}. This blow-up alternative appears precisely because the coercive Hessian term $H_R(t)$ is discarded to obtain \eqref{eq:BL-intro}; keeping it is the starting point of our new argument.
\end{humanblock}

\begin{aiblock}[overlay last={}]
To implement the defect-to-Riccati strategy at fourth order, we retain a weighted Hessian defect and couple that defect back to the localized virial quantity. We choose the exponentially localized quartic multiplier
\begin{equation}\label{eq:gradphi-intro}
 \nabla\phi_R(x)=x\exp\bigl(-|x|^4/R^4\bigr)
\end{equation}
and define
\begin{equation}\nonumber
 \omega_R(x)=1-\exp\bigl(-|x|^4/R^4\bigr),
 \qquad
 D_R(u)=\int_{\R^N}\omega_R|D^2u|_F^2 dx,
 \qquad
 |D^2u|_F^2 = \sum_{j,k=1}^N |\partial^2_{jk} u|^2.
\end{equation}
The crucial feature is that the same defect $\omega_R$ controls three quantities simultaneously:
\begin{enumerate}[label=(\roman*)]
 \item the nonlinear localization error;
 \item the loss of coercivity in the principal Hessian term;
 \item the localized virial quantity itself.
\end{enumerate}
More precisely, the main estimates have the schematic form
\begin{align}
 \int_{\R^N}\omega_R|u|^{2+8/N} dx &\le \eps D_R(u)+O_{N,\eps,M}(R^{-4}), \label{eq:non-est-intro}\\
 M_R'(t) &\le 16E(u_0)-c_ND_R(u(t))+O_{N,M}(R^{-4}), \label{eq:coe-vir-intro}\\
 |M_R(u)| &\le C_NM(u)+C_NR M(u)^{3/4}D_R(u)^{1/4}. \label{eq:vir-qua-ineq}
\end{align}
The first estimate is the genuinely radial input. It is proved on dyadic annuli by the elementary change of variables $r=\rho s$, which reduces each annulus to the fixed interval $s\in(1/2,4)$. At the mass-critical exponent the annular nonlinear term contains exactly the power $D_R^{1/N}$. Since $1/N<1$ for $N\ge2$, Young's inequality absorbs it into the weighted Hessian defect.

After fixing $R$ sufficiently large, negative energy gives
\[
 M_R'(t)\le -c_0-c_1D_R(u(t)).
\]
Thus $M_R(t)$ eventually becomes negative. Writing $y(t)=-M_R(t)$ and using the virial--defect estimate once $y$ is large, we obtain
\[
 D_R(u(t))\gtrsim R^{-4}M(u_0)^{-3}y(t)^4,
\]
and therefore
\[
 y'(t)\gtrsim R^{-4}M(u_0)^{-3}y(t)^4.
\]
Such a differential inequality cannot persist for all positive times. This Riccati-type closure is the step that rules out the global grow-up branch.

The exponential profile is important for this closure. The localized quadratic weight \eqref{eq:BL-phiR} has zero kinetic defect throughout that ball while its gradient is nonzero there; hence its localized virial quantity cannot be controlled solely by the same defect appearing with a good sign in the derivative. For \eqref{eq:gradphi-intro}, both quantities vanish at the origin at compatible quartic order, and the global relation
\[
 |\nabla\phi_R|^4\lesssim R^4\omega_R
\]
provides precisely the bridge needed in Section~\ref{sec:virial}.
\end{aiblock}

\begin{humanblock}
\begin{remark}[The nonradial problem]
The radial assumption is used only in Proposition~\ref{prop:radial-interpolation}, where the weighted nonlinear term is reduced to a one-dimensional estimate on radial annuli. The rest of the argument -- the exponential multiplier, the localized virial identity, the virial--defect estimate, and the final Riccati argument -- does not rely on radial symmetry.

This suggests that the main obstacle to treating general $H^2(\mathbb R^N)$ data is to find a nonradial analogue of Proposition~\ref{prop:radial-interpolation}. More precisely, one would like an estimate of the form
\[
\int_{\mathbb R^N}\omega_R(x)|u(x)|^{2+8/N} dx
\le
\varepsilon \int_{\mathbb R^N}\omega_R(x)|D^2u(x)|_F^2 dx + C_{\varepsilon,M(u_0)}R^{-4}.
\]
For radial functions, this follows from the annular rescaling $r=\rho s$ and a one-dimensional order-two Gagliardo--Nirenberg inequality. In the nonradial setting, this reduction is no longer available. There is also an additional geometric difficulty: a localization centered at the origin does not rule out concentration occurring away from the origin.

It would therefore be interesting to understand whether the radial assumption can be removed by a different localization procedure, for example by allowing the center of the multiplier to move, or by using an interaction-type virial argument. A suitable nonradial weighted interpolation estimate would also be enough to extend the present finite-time blow-up argument.
\end{remark}

The paper is organized as follows. Section 2 introduces the notation and preliminary material, including the $H^2$-subcritical local theory, our Hessian conventions, and the quartic defect. Section 3 establishes the radial weighted interpolation estimate, while Section 4 develops the geometry of the exponential multiplier and the associated defect. In Section 5, we derive the coercive localized virial inequality, and in Section 6, we prove the virial--defect bound. Section 7 contains the proof of Theorem~\ref{thm:main}, and Section 8 establishes the finite-time strong instability result stated in Corollary~\ref{coro-insta}.

\end{humanblock}

\section*{Statement of AI Use}

\begin{humanblock}
This paper was developed through collaboration between researchers and Muse Spark (AI model) via the \href{http://meta.ai}{meta.ai} chat interface. The model helped explore ideas, develop candidate arguments, and draft material. Researchers guided the work, checked and corrected the mathematics, and take ownership for the final manuscript. Following \cite{schmitt2025extremal}, margin markers identify human-drafted \!\!\HumanLabel and AI-assisted material \!\!\AILabel separately.
\end{humanblock}

\section*{Concurrent work}

\begin{humanblock}
We are not aware of any concurrent work.
\end{humanblock}

\section{Preliminaries}

\begin{aiblock}
\subsection{Notation and a Sobolev estimate}

For $N\geq2$, we set
\[
C^\infty_{c,\rm rad}(\mathbb R^N):=\left\{\phi\in C^\infty_c(\mathbb R^N):\phi(x)=\widetilde{\phi}(|x|)\right\}
\]
and define the radial Sobolev space as its closure under the $H^2$-norm, i.e.,
\[
H^2_{\rm rad}(\R^N):=\overline{C^\infty_{c,\mathrm{rad}}(\R^N)}^{H^2(\R^N)}.
\]
For $N\ge2$, $H^2_{\rm rad}(\R^N)$ coincides with $\{u\in H^2(\R^N):u\text{ radial}\}$ and $C^\infty_{c,\rm rad}(\mathbb R^N)$ is dense in $H^2_{\rm rad}(\mathbb R^N)$ by cut-off and mollification preserving radial symmetry.

We will also use the following consequence of the Sobolev and Gagliardo--Nirenberg inequalities.

\begin{lemma}[Sobolev--Gagliardo--Nirenberg estimate]\label{lem:H2-Lq}
For every $N\geq2$,
\[
H^2(\mathbb R^N) \hookrightarrow L^{2+8/N}(\mathbb R^N)
\]
continuously. More precisely,
\[
\|u\|_{2+8/N} \lesssim_N \|u\|_2^{\frac{4}{N+4}} \|\Delta u\|_2^{\frac{N}{N+4}}.
\]
In particular, if $u_n\to u$ in $H^2(\mathbb R^N)$, then
\[
u_n\to u \qquad\text{in }L^{2+8/N}(\mathbb R^N).
\]
\end{lemma}

\begin{proof}
For $N\leq4$, the Sobolev embedding gives
\[
H^2(\mathbb R^N)\hookrightarrow L^r(\mathbb R^N)
\]
for every finite $2\leq r<\infty$. For $N\geq5$, the endpoint Sobolev embedding gives
\[
H^2(\mathbb R^N) \hookrightarrow L^{\frac{2N}{N-4}}(\mathbb R^N),
\]
and
\[
2+\frac8N<\frac{2N}{N-4}.
\]
Interpolating between $L^2$ and the corresponding Sobolev endpoint yields
\[
\|u\|_{2+8/N} \lesssim_N \|u\|_2^{\frac{4}{N+4}} \|\Delta u\|_2^{\frac{N}{N+4}}.
\]
The last assertion follows immediately from convergence in $H^2(\mathbb R^N)$.
\end{proof}

\subsection{$H^2$ local theory}
Consider the $H^2$-subcritical fourth-order nonlinear Schr\"odinger equation
\[
i\partial_tu-\Delta^2u+\mu\Delta u =\lambda |u|^\alpha u,
\qquad
u(0)=u_0\in H^2(\mathbb R^N),
\]
where $\mu\in\{-1,0,1\}$, $\lambda\in\mathbb C$, $\alpha>0$ and $\alpha<\frac{8}{N-4}$ when $N\ge 5$.

The local well-posedness theory in the full $H^2$-subcritical range was established by Liu and Zhang \cite{LZ}, using a fixed-point argument based on Strichartz estimates, Besov spaces and fractional time and space derivatives. This refined approach removes the additional regularity restrictions on the power nonlinearity that arise in a direct adaptation of the standard second-order NLS argument. Earlier $H^2$ local theories were considered by Pausader \cite{Pausader-DPDE} and Dinh \cite{Dinh2018,Dinh}; see in particular \cite[Remark~3.1]{Dinh} for a discussion of this regularity issue.

More precisely, for every $u_0\in H^2(\mathbb R^N)$, there exist maximal times $T_-,T_+\in(0,\infty]$ and a unique maximal solution (see \cite[Corollary 1.6]{LZ})
\[
u\in C((-T_-,T_+); H^2(\mathbb R^N)),
\]
depending continuously on the initial data. Moreover, the usual blow-up alternative holds:
\[
T_+<\infty \quad\Longrightarrow\quad
\lim_{t\uparrow T_+}\|u(t)\|_{H^2}=\infty,
\]
with the analogous statement backward in time. In addition, when $\lambda \in \mathbb R$, there are conservation laws of mass and energy
\begin{align}
M(u(t)) &= \|u(t)\|^2_2 = M(u_0), \tag{Mass} \\
E(u(t)) &= \frac{1}{2} \|\Delta u(t)\|^2_2 + \frac{\mu}{2}\|\nabla u(t)\|^2_2 +\frac{\lambda}{\alpha+2} \|u(t)\|^{\alpha+2}_{\alpha+2} = E(u_0). \tag{Energy}
\end{align}
In particular, the homogeneous mass-critical biharmonic nonlinear Schr\"odinger equation \eqref{eq:bnls} corresponds to 
\[
\mu=0, \qquad \lambda =-1, \qquad \alpha=\frac8N,
\]
which belongs to the $H^2$-subcritical range for every $N\ge1$.  So the above local theory applies to \eqref{eq:bnls}. Since the mass is conserved, the blowup alternative is equivalent to 
\begin{equation}\label{eq:blowup-alt}
 T_+<\infty\quad\Longrightarrow\quad
 \lim_{t\uparrow T_+}\|\Delta u(t)\|_2=\infty,
\end{equation}
with the analogous assertion backward in time. In addition, rotational invariance of the equation and uniqueness imply that radial initial data give rise to radial solutions.

Throughout this paper, we denote
\begin{equation}\nonumber
 m=M(u_0)=\|u(t)\|_2^2.
\end{equation}
Observe that if $E(u_0)<0$, then $m>0$.

\subsection{Hessian conventions}

For a complex-valued function $u$, let
\[
 |D^2u|_F^2=\sum_{j,k=1}^N|\partial^2_{jk}u|^2
\]
denote the Frobenius norm of the Hessian. By Plancherel's identity,
\begin{equation}\label{eq:frob-planch}
 \int_{\R^N}|D^2u|_F^2 dx
 =\int_{\R^N}|\xi|^4|\widehat u(\xi)|^2 d\xi
 =\|\Delta u\|_2^2.
\end{equation}
Pointwise Cauchy--Schwarz also gives
\begin{equation}\label{eq:lap-hess}
 |\Delta u|^2\le N|D^2u|_F^2.
\end{equation}

If $u=u(r)$ is radial and $e_r=x/r$, then, for $r>0$,
\begin{equation}\nonumber
 D^2u =u_{rr} e_r\otimes e_r  +\frac{u_r}{r}\bigl(I-e_r\otimes e_r\bigr),
\end{equation}
where $e_r\otimes e_r$ is the orthogonal projection onto the radial direction and $I-e_r\otimes e_r$ the projection onto the tangent sphere. They are orthogonal for the Frobenius product and $|e_r\otimes e_r|_F^2=1$, $|I-e_r\otimes e_r|_F^2=N-1$, hence
\begin{equation}\label{eq:radial-hess}
 |D^2u|_F^2 =|u_{rr}|^2+(N-1)\left|\frac{u_r}{r}\right|^2
\end{equation}
for almost every $r>0$. Applied to $\operatorname{Re} u$ and $\operatorname{Im} u$, it remains valid for complex-valued $u$.

\subsection{The defect quantities}

For $R>0$, set
\begin{equation}\nonumber
 h(s)=e^{-s^4},
 \qquad
 \omega_R(x)=1-h(|x|/R),
 \qquad
 D_R(u)=\int_{\R^N}\omega_R|D^2u|_F^2 dx.
\end{equation}
The elementary inequalities
\begin{equation}\label{eq:omega-basic}
 c\min\{s^4,1\}\le 1-e^{-s^4}\le \min\{s^4,1\},
 \qquad
 s^4e^{-s^4}\le1-e^{-s^4}
\end{equation}
hold for all $s\ge0$. The second follows from $e^{s^4}\ge1+s^4$.
\end{aiblock}

\section{The radial weighted interpolation estimate}\label{sec:radial}
\begin{humanblock}
This section establishes the radial interpolation estimate \eqref{eq:non-est-intro}. It is the first key inequality and provides
the control of the localized nonlinearity by the quartic defect.

\begin{proposition}[Radial quartic-defect  interpolation]\label{prop:radial-interpolation}
Let $N\ge2$. For every $u\in H^2_{\rm rad}(\R^N)$, every $R>0$, and every $\eps>0$, 
\begin{equation}\label{eq:radial-interp}
 \int_{\R^N}\omega_R|u|^{2+8/N} dx
 \le \eps D_R(u) +C_{N,\eps}R^{-4}  \left( \|u\|_2^{\frac{2(N+3)}{N-1}}+\|u\|_2^{2+8/N} \right).
\end{equation}
The constant is independent of $u$ and $R$.
\end{proposition}

We give a proof entirely in the standard radial variable, using only the change of variables $r=\rho s$ on each annulus.

\subsection{A fixed-interval order-two estimate}

\begin{lemma}\label{lem:fixed-interval}
There exists $C_N>0$ such that every $U\in H^2(1/2,4)$ satisfies
\begin{equation}\label{eq:fixed-interval}
 \int_1^2|U(s)|^{2+8/N}s^{N-1} ds
 \le C_N Q^{1/N}\mu^{1+3/N}+C_N\mu^{1+4/N},
\end{equation}
where
\[
 \mu=\int_{1/2}^4|U(s)|^2s^{N-1} ds
\]
and
\[
 Q=\int_{1/2}^4 \left( |U''(s)|^2+(N-1)\left|\frac{U'(s)}s\right|^2\right)s^{N-1} ds.
\]
\end{lemma}
\end{humanblock}

\begin{aiblock}
\begin{proof}
Choose $\eta\in C_c^\infty(1/2,4)$ with $\eta\equiv1$ on $[1,2]$. Since $s\simeq1$ on $(1/2,4)$, weighted and unweighted $L^2$ norms are equivalent there. The one-dimensional order-two Gagliardo--Nirenberg inequality gives
\begin{equation}\label{eq:1d-GN}
 \|F\|_{\infty}
 \le C\|F''\|_2^{1/4}\|F\|_2^{3/4}
\end{equation}
for $F\in H^2(\R)$. Applying this to $F=\eta U$ and using the fixed support of $\eta$,
\[
 \|\eta U\|_2^2\le C_N\mu,
 \qquad
 \|(\eta U)''\|_2^2\le C_N(Q+\mu).
\]
Indeed, for $N\ge2$ the term involving $U'$ is controlled by $Q$ because $s$ stays between $1/2$ and $4$.

Now, inserting the cutoff $\eta$, interpolating between $L^2$ and $L^\infty$, and using \eqref{eq:1d-GN} yields
\begin{align*}
 \int_1^2|U|^{2+8/N}s^{N-1} ds
 &\le C_N\|\eta U\|_\infty^{8/N}\|\eta U\|_2^2\\
 &\le C_N\|(\eta U)''\|_2^{2/N}\|\eta U\|_2^{2+6/N}\\
 &\le C_N(Q+\mu)^{1/N}\mu^{1+3/N}.
\end{align*}
Since $1/N\le1$,
\[
 (Q+\mu)^{1/N}\le Q^{1/N}+\mu^{1/N},
\]
and \eqref{eq:fixed-interval} follows.
\end{proof}

\subsection{Dyadic annuli and the change of variables $r=\rho s$}

We first take $u\in C_{c,\mathrm{rad}}^\infty(\R^N)$. Fix $R>0$ and set
\begin{equation}\nonumber
 \rho_j=2^jR,
 \qquad
 A_j=\{\rho_j<|x|<2\rho_j\},
 \qquad
 A_j^*=\{\rho_j/2<|x|<4\rho_j\},
 \qquad j\in\mathbb Z.
\end{equation}
Define
\begin{equation}\nonumber
 d_j=\min\left\{\left(\frac{\rho_j}{R}\right)^4,1\right\},
 \qquad
 \alpha_j=d_j\rho_j^{-4}.
\end{equation}
By \eqref{eq:omega-basic}, uniformly for $x\in A_j^*$,
\begin{equation}\label{eq:omega-annulus}
 c d_j\le\omega_R(x)\le C d_j.
\end{equation}

Write $u=u(r)$ and make the fixed-domain change of variables
\begin{equation}\label{eq:Uj}
 r=\rho_js,
 \qquad
 U_j(s)=\rho_j^{N/2}u(\rho_js),
 \qquad \frac12<s<4.
\end{equation}
Set
\begin{equation}\nonumber
 \mu_j=\int_{1/2}^4|U_j|^2s^{N-1}ds
\end{equation}
and
\begin{equation}\nonumber
 Q_j=\int_{1/2}^4
 \left(
 |U_j''|^2+(N-1)\left|\frac{U_j'}s\right|^2
 \right)s^{N-1}ds.
\end{equation}
The $L^2$-critical normalization in \eqref{eq:Uj} gives the exact scaling identities
\begin{equation}\nonumber
 \int_{A_j^*}|u|^2 dx=|\sphere^{N-1}|\mu_j,
\end{equation}
\begin{equation}\label{eq:annular-scaling-hess}
 \int_{A_j^*}|D^2u|_F^2 dx
 =|\sphere^{N-1}|\rho_j^{-4}Q_j,
\end{equation}
and, because $\frac N2\left(2+\frac8N\right)=N+4$,
\begin{equation}\label{eq:annular-scaling-nl}
 \int_{A_j}|u|^{2+8/N} dx
 =|\sphere^{N-1}|\rho_j^{-4}
 \int_1^2|U_j|^{2+8/N}s^{N-1}ds.
\end{equation}
Equation \eqref{eq:annular-scaling-hess} is exactly where the radial Hessian formula \eqref{eq:radial-hess} is used.

Let
\begin{equation}\nonumber
 D_j=\int_{A_j^*}\omega_R|D^2u|_F^2 dx.
\end{equation}
From \eqref{eq:omega-annulus} and \eqref{eq:annular-scaling-hess},
\begin{equation}\nonumber
 D_j\ge c_Nd_j\rho_j^{-4}Q_j=c_N\alpha_jQ_j.
\end{equation}
Using \eqref{eq:omega-annulus}, \eqref{eq:annular-scaling-nl}, and Lemma~\ref{lem:fixed-interval}, we get
\begin{align}
 \int_{A_j}\omega_R|u|^{2+8/N} dx
 &\le C_N\alpha_j
 \left(Q_j^{1/N}\mu_j^{1+3/N}+\mu_j^{1+4/N}\right)\notag\\
 &\le C_N\alpha_j^{1-1/N}D_j^{1/N}\mu_j^{1+3/N}
 +C_N\alpha_j\mu_j^{1+4/N}.
 \nonumber
\end{align}
Young's inequality with conjugate exponents $N$ and $N/(N-1)$ yields, for every $\delta>0$,
\begin{equation}\label{eq:local-annulus}
 \int_{A_j}\omega_R|u|^{2+8/N} dx
 \le \delta D_j
 +C_{N,\delta}\alpha_j\mu_j^{\frac{N+3}{N-1}}
 +C_N\alpha_j\mu_j^{1+4/N}.
\end{equation}
Here
\[
 \left(1+\frac3N\right)\frac{N}{N-1}
 =\frac{N+3}{N-1}.
\]

\subsection{Infinite-annulus summation}

The coefficient in \eqref{eq:local-annulus} has the uniform critical-scale bound
\begin{equation}\label{eq:alpha-bound}
 \alpha_j=d_j\rho_j^{-4}\le R^{-4}.
\end{equation}
Indeed, if $\rho_j\le R$, then $\alpha_j=R^{-4}$; if $\rho_j\ge R$, then $\alpha_j=\rho_j^{-4}\le R^{-4}$.

The enlarged annuli $A_j^*$ have uniformly bounded overlap. Consequently,
\begin{equation}\nonumber
 \sum_{j\in\mathbb Z}D_j\le C D_R(u),
 \qquad
 \sum_{j\in\mathbb Z}\mu_j\le C_N\|u\|^2_2.
\end{equation}
For every $\beta\ge1$,
\begin{equation}\label{eq:l1-lbeta}
 \sum_j\mu_j^\beta\le\left(\sum_j\mu_j\right)^\beta.
\end{equation}
This is first applied to finite partial sums and then extended by monotone convergence, so there is no issue with the infinitely many annuli accumulating at the origin.

Summing \eqref{eq:local-annulus}, using \eqref{eq:alpha-bound}--\eqref{eq:l1-lbeta}, and choosing $\delta$ small enough to absorb the fixed overlap constant gives \eqref{eq:radial-interp} for smooth compactly supported radial functions.

Finally, $C_{c,\mathrm{rad}}^\infty(\R^N)$ is dense in $H^2_{\mathrm{rad}}(\R^N)$. If $u_n\to u$ in $H^2(\mathbb R^N)$, then
\[
 \omega_R^{1/2}D^2u_n\to\omega_R^{1/2}D^2u
 \quad\text{in }L^2(\mathbb R^N),
\]
and $u_n\to u$ in $L^{2+8/N}(\mathbb R^N)$ by the $H^2$-Sobolev embedding. Passing to the limit proves Proposition~\ref{prop:radial-interpolation}.
\end{aiblock}

\section{Geometry of the exponential quartic multiplier}\label{sec:geometry}
\begin{humanblock}
Define the radial function $\phi_R$ by
\begin{equation}\label{eq:phi-def}
 \phi_R'(r)=r h(r/R),
 \qquad h(s)=e^{-s^4},
 \qquad \phi_R(0)=0.
\end{equation}
Equivalently,
\begin{equation}\nonumber
 \nabla\phi_R(x)=x h(|x|/R).
\end{equation}
The vector field $\nabla\phi_R$ is bounded, with $\|\nabla\phi_R\|_\infty\lesssim R$, and all multiplier derivatives are bounded at their natural scales.

\begin{lemma}[Hessian geometry]
Writing $s=r/R$, the tangential and radial eigenvalues of $D^2\phi_R$ are
\begin{equation}\nonumber
 \lambda_{\rm tan}=h(s),
 \qquad
 \lambda_{\rm rad}=h(s)(1-4s^4).
\end{equation}
Consequently, as quadratic forms,
\begin{equation}\label{eq:hessian-defect}
 I-D^2\phi_R\ge\omega_R I.
\end{equation}
Moreover,
\begin{equation}\label{eq:lap-phi}
 \Delta\phi_R=h(s)(N-4s^4).
\end{equation}
\end{lemma}
\end{humanblock}

\begin{aiblock}
\begin{proof}
For a radial function, the tangential Hessian eigenvalue is $\phi_R'(r)/r=h(s)$. The radial eigenvalue is
\[
 \phi_R''(r)=h(s)+rR^{-1}h'(s)=h(s)(1-4s^4).
\]
Both eigenvalues are at most $h(s)$, so $D^2\phi_R\le h(s)I$, which gives \eqref{eq:hessian-defect}. Finally,
\[
 \Delta\phi_R=\phi_R''+\frac{N-1}{r}\phi_R'
 =h(s)(N-4s^4).
\]
\end{proof}
\end{aiblock}

\begin{humanblock}
\begin{lemma}[Derivative bounds]\label{lem:derivative-bounds}
For all $R>0$,
\begin{equation}\label{eq:derivative-bounds}
 |\nabla^2\Delta\phi_R|_F+|\Delta^2\phi_R|
 \le C_NR^{-2}\omega_R^{1/2},
 \qquad
 |\Delta^3\phi_R|\le C_NR^{-4}.
\end{equation}
If $g_R=\omega_R^{1/2}$, then $g_R$ is smooth on $\R^N$ and
\begin{equation}\label{eq:lap-g}
 \|\Delta g_R\|_\infty\le C_NR^{-2}.
\end{equation}
\end{lemma}
\end{humanblock}

\begin{aiblock}
\begin{proof}
First, use \eqref{eq:radial-hess} to write
\[
|\nabla^2 \Delta \phi_R|_F^2= |(\Delta \phi_R)''|^2+(N-1)\Big|\frac{(\Delta \phi_R)'}{r}\Big|^2.
\]
Then, use \eqref{eq:phi-def} to rescale $\phi_R(x)=R^2\phi_1(x/R)$. Near the origin,
\[
 \phi_1'(r)=r-r^5+O(r^9),
 \qquad
 \phi_1(r)=\frac{r^2}{2}-\frac{r^6}{6}+O(r^{10}).
\]
Hence every fourth derivative of $\phi_1-|x|^2/2$ is $O(|x|^2)$, while every sixth derivative is bounded. Since $\omega_1^{1/2}\simeq\min\{|x|^2,1\}$ and all derivatives decay exponentially at infinity, the $R=1$ estimates are global. Scaling gives \eqref{eq:derivative-bounds}. 

For \eqref{eq:lap-g}, write
\[
 g_R(x)=\frac{|x|^2}{R^2} \left( \frac{1-e^{-|x|^4/R^4}}{|x|^4/R^4} \right)^{1/2}.
\]
The parenthesized factor is smooth and positive as a function of $|x|^4/R^4$ near zero. Thus $g_R$ is smooth at the origin, and its second derivatives are bounded by $C_NR^{-2}$.
\end{proof}
\end{aiblock}

\begin{humanblock}
\begin{remark}[Why the exponential profile is matched to the defect]
The global relation
\begin{equation}\label{eq:grad4-defect}
 |\nabla\phi_R(x)|^4\le C R^4\omega_R(x)
\end{equation}
plays an important role in the argument. For a standard localization that coincides with $|x|^2/2$ on a ball, one has $I-D^2\phi_R=0$ in that region, whereas $\nabla\phi_R$ does not vanish there. As a result, the localized virial quantity cannot be controlled solely by the same defect that appears with a favorable sign in its derivative. The exponential profile is chosen precisely to avoid this mismatch.
\end{remark}
    
\end{humanblock}

\section{Localized biharmonic virial inequality}\label{sec:virial-time-deri}

\begin{humanblock}
This section is devoted to the localized biharmonic virial estimate \eqref{eq:coe-vir-intro}. It allows us to control the time derivative of the localized virial quantity not only by the conserved energy and a small localization error, but also by a strictly negative multiple of a positive defect quantity.

We first perform the computation for sufficiently regular solutions; the passage to arbitrary maximal $H^2$-solutions is explained in Remark~\ref{rem:H2-justification} below.

For a smooth real-valued function $\phi$ with sufficiently bounded derivatives, define
\begin{equation}\nonumber
 M_\phi(u)=2 \operatorname{Im}\int_{\R^N}\overline u \nabla\phi\cdot\nabla u dx.
\end{equation}

We have the following localized virial identity, see \cite[Lemma 3.1]{BL} and \cite[Lemma 4.3]{Dinh}.  

\begin{proposition}[Localized virial identity]
Let $u$ be a $H^2$-solution of \eqref{eq:bnls} defined on the maximal time interval $(-T_-,T_+)$. Then for all $t\in (-T_-,T_+)$, 
\begin{align}
 \frac{d}{dt}M_\phi(u)
 &=8\operatorname{Re}\sum_{i,j,k=1}^N
 \int \partial^2_{jk}\phi \partial^2_{ik}\overline{u} \partial^2_{ij} u dx
 -4\operatorname{Re}\sum_{j,k=1}^N
 \int \partial^2_{jk}\Delta\phi  \partial_j \overline{u} \partial_k u dx\notag\\
 &\quad
 -2\int \Delta^2\phi |\nabla u|^2 dx
 +\int \Delta^3\phi |u|^2 dx
 -\frac{8}{N+4}\int \Delta\phi |u|^{2+8/N} dx.
 \label{eq:exact-virial}
\end{align}
In particular, for the exact quadratic weight $\phi(x)=\frac{|x|^2}{2}$, one has
\begin{align}
 \frac{d}{dt}M_{|x|^2/2}(u)
 &=8\|\Delta u\|_2^2
 -\frac{8N}{N+4}\|u\|_{2+8/N}^{2+8/N}\notag\\
 &=8\|\Delta u\|_2^2
 -\frac{16}{2+8/N}\|u\|_{2+8/N}^{2+8/N}
 =16E(u_0).
 \nonumber
\end{align}
\end{proposition}

Let $\phi_R$ be the function defined in \eqref{eq:phi-def}. Set
\begin{equation}\nonumber
 M_R(u)=2 \operatorname{Im}\int_{\R^N}\overline u \nabla\phi_R\cdot\nabla u dx,
 \qquad M_R(t)=M_R(u(t)).
\end{equation}
The integral is finite for every $u\in H^2(\mathbb R^N)$ because $\nabla\phi_R\in L^\infty(\mathbb R^N)$. We will prove the following result.

\begin{proposition}[Coercive virial defect]\label{prop:coercive}
Let $u$ be a radial $H^2$-solution to \eqref{eq:bnls} defined on the maximal time interval $(-T_-,T_+)$. There exist constants $c_N,C_N>0$ such that for every $R>0$ and every $t\in (-T_-,T_+)$,
\begin{equation}\label{eq:coercive}  
 M_R'(t)
 \le16E(u_0)-c_ND_R(u(t))+C_NR^{-4}G_N(m),
\end{equation}
where
\begin{equation}\nonumber
 G_N(m)=m+m^{\frac{N+3}{N-1}}+m^{1+4/N}, \qquad m=M(u_0).
\end{equation}
\end{proposition}
\end{humanblock}

\begin{aiblock}
\begin{proof}
We need to control each term in the localized virial identity \eqref{eq:exact-virial}.

\textbf{1. The principal Hessian term.}

By \eqref{eq:hessian-defect}, for every fixed $i$ and $x$,
\begin{equation} \label{eq:hess-term}
 \operatorname{Re}\sum_{j,k} \partial^2_{jk} \phi_R \partial^2_{ik}\overline{u} \partial^2_{ij} u
 \le \sum_j|\partial^2_{ij} u|^2-\omega_R\sum_j|\partial^2_{ij}u|^2.
\end{equation}
To see this, write $z^{(i)} = (\partial^2_{i1}u,...,\partial^2_{iN}u) \in \mathbb C^N$. Then
\[
\sum_{j,k} \partial^2_{jk} \phi_R \partial^2_{ik}\overline{u} \partial^2_{ij} u = \langle D^2 \phi_R z^{(i)}, z^{(i)}\rangle_{\mathbb C^N}.
\]
Since $D^2\phi_R$ is real symmetric, this Hermitian quadratic form is real. So, the real part is actually harmless. Using \eqref{eq:hessian-defect} as quadratic forms, we obtain
\[
\operatorname{Re} \sum_{j,k} \partial^2_{jk} \phi_R \partial^2_{ik}\overline{u} \partial^2_{ij} u \leq (1-\omega_R) \sum_{j} |\partial^2_{ij} u|^2,
\]
which proves \eqref{eq:hess-term}.

Summing \eqref{eq:hess-term} over $i$ and integrating gives
\begin{equation}\label{eq:principal}
 8\operatorname{Re}\sum_{i,j,k}\int \partial^2_{jk} \phi_R \partial^2_{ik}\overline{u} \partial^2_{ij}u dx
 \le8\|\Delta u\|_2^2-8D_R(u),
\end{equation}
where \eqref{eq:frob-planch} was used.

\textbf{2. The lower-order linear terms.}

The two gradient terms in \eqref{eq:exact-virial} are bounded in absolute value, using Lemma~\ref{lem:derivative-bounds}, by
\begin{equation}\label{eq:lower-grad}
 C_NR^{-2}\int g_R|\nabla u|^2 dx,
 \qquad g_R=\omega_R^{1/2}.
\end{equation}
In fact, the term involving $\Delta^2 \phi_R$ is clear. Let us consider the term involving $\partial^2_{jk} \Delta \phi_R$. Write
\[
\sum_{j,k=1}^N \partial^2_{jk}\Delta \phi_R \partial_j \overline{u} \partial_k u = \langle \nabla^2 \Delta \phi_R \nabla u, \nabla u\rangle_{\mathbb C^N}.
\]
This gives
\[
\Big|\sum_{j,k=1}^N \partial^2_{jk}\Delta \phi_R \partial_j \overline{u} \partial_k u  \Big| \le \|\nabla^2 \Delta \phi_R\|_{\rm op} |\nabla u|^2 \le |\nabla^2 \Delta \phi_R|_F |\nabla u|^2,
\]
which together with \eqref{eq:derivative-bounds} yields \eqref{eq:lower-grad}.

Integration by parts gives the exact identity
\begin{equation}\nonumber
 \int g_R|\nabla u|^2 dx
 =-\operatorname{Re}\int g_R\overline u \Delta u dx
 +\frac12\int \Delta g_R|u|^2 dx.
\end{equation}
By \eqref{eq:lap-hess},
\begin{align}
 \left|\int g_R\overline u \Delta u dx\right|
 &\le \|u\|_2
 \left(\int g_R^2|\Delta u|^2 dx\right)^{1/2}\\
 &\le N^{1/2}m^{1/2}D_R(u)^{1/2}.
\end{align}
Together with \eqref{eq:lap-g},
\begin{equation}\label{eq:g-grad-control}
 \int g_R|\nabla u|^2 dx
 \le C_Nm^{1/2}D_R(u)^{1/2}+C_NR^{-2}m.
\end{equation}
The sixth-derivative term involving $\Delta^3 \phi_R$ is bounded by $C_NR^{-4}m$ using \eqref{eq:derivative-bounds}. Using Young's inequality, for every $\eps>0$, all lower-order linear terms obey
\begin{equation}\label{eq:lin-error}
 |\mathrm{Err}_{\rm lin}|
 \le \eps D_R(u)+C_{N,\eps}R^{-4}m,
\end{equation}
where
\[
\mathrm{Err}_{\rm lin}:=-4\operatorname{Re}\sum_{j,k=1}^N \int \partial^2_{jk}\Delta\phi_R  \partial_j \overline{u} \partial_k u dx -2\int \Delta^2\phi_R |\nabla u|^2 dx  +\int \Delta^3\phi_R |u|^2 dx.
\]

\textbf{3. The nonlinear term.}

Using \eqref{eq:lap-phi},
\begin{align}
 -\frac{8}{N+4}\int\Delta\phi_R|u|^{2+8/N} dx
 &=-\frac{8N}{N+4}\|u\|_{2+8/N}^{2+8/N}
 +\mathrm{Err}_{\rm nl},
 \label{eq:nl-decomp}
\end{align}
where
\begin{equation}\nonumber
 \mathrm{Err}_{\rm nl}
 :=\frac{8}{N+4}\int
 \bigl(N(1-h(s))+4s^4h(s)\bigr)|u|^{2+8/N} dx.
\end{equation}
By \eqref{eq:omega-basic},
\begin{equation}\nonumber
 0\le\mathrm{Err}_{\rm nl}
 \le C_N\int\omega_R|u|^{2+8/N} dx.
\end{equation}
Proposition~\ref{prop:radial-interpolation} therefore yields, for radial $u$,
\begin{equation}\label{eq:nl-error}
 \mathrm{Err}_{\rm nl}
 \le\eps D_R(u)
 +C_{N,\eps}R^{-4}
 \left(m^{\frac{N+3}{N-1}}+m^{1+4/N}\right).
\end{equation}

\textbf{4. The energy functional.}

The two bulk terms in \eqref{eq:principal} and \eqref{eq:nl-decomp} combine exactly into the conserved energy:
\begin{equation}\label{eq:energy-bulk}
 8\|\Delta u\|_2^2
 -\frac{8N}{N+4}\|u\|_{2+8/N}^{2+8/N}
 =8\|\Delta u\|_2^2
 -\frac{16}{2+8/N}\|u\|_{2+8/N}^{2+8/N}
 =16E(u_0).
\end{equation} 
Collecting \eqref{eq:principal}, \eqref{eq:lin-error}, \eqref{eq:nl-decomp}, \eqref{eq:nl-error}  and \eqref{eq:energy-bulk} yields \eqref{eq:coercive}. The proof is complete. 
\end{proof}

\begin{remark}[Justification for $H^2$-solutions]
\label{rem:H2-justification}
We briefly justify the preceding computation for a general maximal $H^2$-solution. The key point is that the fourth-order Strichartz estimates gain one derivative, so that two derivatives of the Duhamel term can be controlled using only one derivative of the nonlinearity; see \cite[Proposition~3.2]{Pausader-DPDE} and \cite[Lemma~2.2]{Dinh}. In particular, for $N\geq 3$ and
\[
F(z)=|z|^{8/N}z,
\]
the estimate
\[
\|\nabla F(u)\|_{L^2(I;L^{\frac{2N}{N+2}})} \lesssim |I|^\theta \|(1-\Delta)u\|_{S(I,L^2)}^{1+8/N}
\]
holds on compact time intervals; see \cite[Lemma~3.2 and Remark~3.1]{Dinh}, where $S(I,L^2)$ is the Biharmonic Strichartz spaces. Thus no $C^2$ regularity of $F$ is required, which is important when $N>8$.

Let $I_1\Subset(-T_-,T_+)$ and set
\[
J_\varepsilon=(1-\varepsilon\Delta)^{-1}, \qquad u_\varepsilon=J_\varepsilon u.
\]
Then
\[
u_\varepsilon\to u \qquad\text{in }C(I_1;H^2(\mathbb R^N)),
\]
while, for each fixed $\varepsilon>0$,
\[
u_\varepsilon\in C(I_1;H^4(\mathbb R^N)).
\]
Moreover,
\[
i\partial_tu_\varepsilon = \Delta^2u_\varepsilon-F(u_\varepsilon)-e_\varepsilon,
\qquad
e_\varepsilon = J_\varepsilon F(u)-F(u_\varepsilon).
\]
Using the $C^1$ estimate for $F$, together with the H\"older continuity of $DF$ when $N>8$, and repeating the H\"older--Sobolev estimates used in the proof of \cite[Lemma~3.2]{Dinh}, one obtains
\[
\|\nabla e_\varepsilon\|_{L^2(I_1;L^{\frac{2N}{N+2}})} \longrightarrow0.
\]
By the homogeneous Sobolev inequality,
\[
e_\varepsilon\to0 \qquad\text{in }L^2(I_1;L^2(\mathbb R^N)).
\]

We may therefore perform the localized virial computation for the forced equation satisfied by $u_\varepsilon$. The terms involving $e_\varepsilon$ are bounded by
\[
C_R\|e_\varepsilon(t)\|_2\|u_\varepsilon(t)\|_{H^1}
\]
and hence vanish in $L^1(I_1)$ as $\varepsilon\to0$. All remaining terms pass to the limit using
\[
u_\varepsilon\to u \quad\text{in }C(I_1;H^2(\mathbb R^N))
\]
and, in particular,
\[
u_\varepsilon\to u \quad\text{in }C(I_1;L^{2+8/N}(\mathbb R^N)).
\]
Passing to the limit in the integrated virial identity gives \eqref{eq:exact-virial} for $u$. Since its right-hand side is continuous under the $H^2$ topology,
\[
M_R\in C^1((-T_-,T_+)),
\]
and \eqref{eq:exact-virial}, and hence \eqref{eq:coercive}, hold pointwise in time.

For $N=2$, the nonlinearity is smooth and the same conclusion follows by the standard $H^2$ approximation argument.
\end{remark}

\end{aiblock}

\section{The virial--defect inequality}\label{sec:virial}

\begin{humanblock}
This section establishes the final ingredient in the blow-up argument, namely the estimate \eqref{eq:vir-qua-ineq}, which controls the localized virial quantity by the quartic defect. Since $\nabla\phi_R$ is bounded, the Cauchy--Schwarz inequality together with mass conservation gives the crude estimate
\[
|M_R(u)|\lesssim R m^{1/2}\|\nabla u\|_2.
\]
This bound is not sufficient to close the argument, since it does not relate the virial quantity to the same defect $D_R(u)$ that appears with a favorable sign in the localized virial inequality. We therefore prove the following sharper estimate.

\begin{proposition}[Virial--defect bound]\label{prop:virial-defect}
Let $u$ be a $H^2$-solution to \eqref{eq:bnls} defined on the maximal time interval $(-T_-,T_+)$. There exists $C_N>0$ such that for every $R>0$ and every $t\in (-T_-,T_+)$,
\begin{equation}\label{eq:virial-defect}
 |M_R(u)| \le C_Nm+C_NR m^{3/4}D_R(u)^{1/4},
 \qquad m=\|u\|_2^2.
\end{equation}
\end{proposition}
\end{humanblock}

\begin{aiblock}
\begin{proof}
Let
\begin{equation}\nonumber
 X=\|\nabla\phi_R\cdot\nabla u\|_2.
\end{equation}
Then
\begin{equation}\label{eq:M-X}
 |M_R(u)|\le2m^{1/2}X.
\end{equation}
Since $|\nabla \phi_R \cdot \nabla u| \leq |\nabla \phi_R| |\nabla u|$,
\[
X^2 \leq \int_{\mathbb R^N} |\nabla \phi_R|^2 |\nabla u|^2 dx.
\]
Using \eqref{eq:grad4-defect}, 
\[
|\nabla \phi_R|^2 \leq R^2 \omega_R^{1/2} = R^2 g_R.
\]
Thanks to \eqref{eq:g-grad-control}, 
\[
X^2 \le C_N m + C_N R^2m^{1/2}D_R(u)^{1/2},
\]
hence
\begin{equation}\label{eq:X-final}
 X\le C_Nm^{1/2}+C_NR m^{1/4}D_R(u)^{1/4}.
\end{equation}
Combining \eqref{eq:M-X} and \eqref{eq:X-final} proves \eqref{eq:virial-defect}.
\end{proof}

\section{Proof of Theorem~\ref{thm:main}}\label{sec:riccati} 

\begin{proof}[Proof of Theorem~\ref{thm:main}]
Write
\begin{equation}\nonumber
 E(u_0)=-e,
 \qquad e>0.
\end{equation}
Fix $R$ sufficiently large that
\begin{equation}\nonumber
 C_NR^{-4}G_N(m)\le8e.
\end{equation}
Proposition~\ref{prop:coercive} gives
\begin{equation}\label{eq:MR-negative}
 M_R'(t)\le-8e-c_ND_R(u(t)).
\end{equation}

Assume for contradiction that $T_+=\infty$. Integrating the constant negative term in \eqref{eq:MR-negative},
\begin{equation}\nonumber
 M_R(t)\le M_R(0)-8et.
\end{equation}
Set
\[
 y(t)=-M_R(t).
\]
There exists $t_0<\infty$ such that
\begin{equation}\label{eq:y-large}
 y(t)\ge2C_Nm>0,
 \qquad t\ge t_0,
\end{equation}
where $C_N$ is at least the constant in Proposition~\ref{prop:virial-defect}. For $t\ge t_0$, \eqref{eq:virial-defect} and \eqref{eq:y-large} give
\[
 \frac12y(t)\le C_NR m^{3/4}D_R(u(t))^{1/4}.
\]
Raising to the fourth power,
\begin{equation}\label{eq:D-lower}
 D_R(u(t))\ge c_NR^{-4}m^{-3}y(t)^4.
\end{equation}
On the other hand, \eqref{eq:MR-negative} gives
\begin{equation}\label{eq:yprime-D}
 y'(t)=-M_R'(t)\ge c_ND_R(u(t)).
\end{equation}
Combining \eqref{eq:D-lower} and \eqref{eq:yprime-D},
\begin{equation}\nonumber
 y'(t)\ge c_NR^{-4}m^{-3}y(t)^4,
 \qquad t\ge t_0.
\end{equation}
Since $y(t)>0$,
\begin{equation}\nonumber
 \frac{d}{dt}y(t)^{-3}
 =-3y(t)^{-4}y'(t)
 \le -c_NR^{-4}m^{-3}.
\end{equation}
Thus $y(t)^{-3}$ reaches zero in finite time, forcing $y(t)$ to become infinite there. This contradicts the global-existence hypothesis: a global $H^2$-solution is continuous on every compact time interval, and since $\nabla\phi_R\in L^\infty$, the quantity $M_R(t)$ is finite and bounded on such intervals. Hence $T_+<\infty$. The blow-up alternative \eqref{eq:blowup-alt} gives the forward $H^2$ divergence.

For the backward direction, define
\begin{equation}\nonumber
 \widetilde u(t,x)=\overline{u(-t,x)}.
\end{equation}
Then $\widetilde u$ solves \eqref{eq:bnls}, is radial, and has the same mass and energy as $u$. Applying the forward argument to $\widetilde u$ gives $T_-<\infty$ and the backward norm divergence.
\end{proof}

\section{Application to strong instability} \label{sec:insta}

\begin{proof}[Proof of Corollary \ref{coro-insta}]
The Pohozaev identities associated with \eqref{eq:ground-state} imply (see \cite[Remark~2.1]{BCGJ})
\[
E(Q)= \frac12\|\Delta Q\|_2^2 - \frac{1}{2+8/N}\|Q\|_{2+8/N}^{2+8/N}=0.
\]
For $c>1$, set
\[
u_{0,c}=cQ.
\]
Then
\[
\|u_{0,c}-Q\|_{H^2}=(c-1)\|Q\|_{H^2}\longrightarrow0
\qquad\text{as }c\downarrow1.
\]
Moreover,
\[
\begin{aligned}
E(cQ)&=\frac{c^2}{2}\|\Delta Q\|_2^2-\frac{c^{2+8/N}}{2+8/N} \|Q\|_{2+8/N}^{2+8/N} \\
&=\frac12\|\Delta Q\|_2^2\left(c^2-c^{2+8/N}\right)<0
\end{aligned}
\]
for every $c>1$. Since $cQ$ is radial, Theorem~\ref{thm:main} implies that the corresponding solution blows up in finite time.
Choosing $c>1$ sufficiently close to $1$ proves Corollary \ref{coro-insta}.
\end{proof}
\end{aiblock}

\section*{Acknowledgments}
The authors would like to thank Ricky Simanjuntak for discussions at various stages of the project and for his feedback on the final draft.


\bibliographystyle{alpha}
\bibliography{bib.bib}

\end{document}